\documentclass[10pt,reqno]{amsart}
\usepackage{graphicx}
\usepackage{verbatim}
\usepackage{textcomp}
\usepackage{amssymb}
\usepackage{amsmath}
\usepackage{latexsym}
\usepackage{amscd}
\usepackage{amsthm}
\usepackage{mathrsfs}
\usepackage{bm}
\usepackage{url}
\usepackage[hidelinks]{hyperref}
\usepackage{bookmark}
\allowdisplaybreaks[3]
\newtheorem{thm}{Theorem}[section]
\newtheorem{corr}[thm]{Corollary}
\newtheorem{lem}[thm]{Lemma}
\newtheorem{prop}[thm]{Proposition}

\theoremstyle{definition}
\newtheorem{defn}{Definition}[section]
\newtheorem*{ack}{Acknowledgment}
\theoremstyle{remark}
\newtheorem{rem}{Remark}[section]
\numberwithin{equation}{section}
\begin{document}

\title[Nonexistence of positive admissible solutions]
{Nonexistence of positive admissible solutions to $p$-Hessian equations with gradient terms}

\author{Guangyue Huang}
\author{Chunlei Luo}
\author{Bingqing Ma}

\address{School of Mathematics and Statistics, Henan Normal University, Xinxiang 453007, P.R.China  }

\email{hgy@htu.edu.cn(G. Huang) }
\email{clluo2024@126.com(C. Luo) }
\email{bqma@htu.edu.cn(B. Ma) }

\thanks{The research of the authors is supported by key projects of the Natural Science Foundation of Henan Province (No. 252300421303) and Key Research Project Plan for Higher Education Institutions of Henan Province (No.27B110003).}
\thanks{Corresponding author: bqma@htu.edu.cn(B. Ma)}

\begin{abstract}
In this paper, we establish Liouville-type theorems for the following $p$-Hessian equations with a gradient  term
\[
\sigma_k\left(-\{\partial_j(|\nabla u|^{p-2}u_i)\}\right)=u^\alpha|\nabla u|^q \quad {\rm in }\ {\mathbb R^n}.
\]
By developing a generalized recurrence formula based on the divergence structure of Newton tensors, we derive a family of weighted integral estimates and obtain nonexistence results for positive $\Gamma_k$-admissible solutions, including the critical case. Furthermore, similar results with respect to $p$-Hessian quotient equations and mixed $p$-Hessian quotient equations can also be achieved. On the other hand, we establish a nonexistence result under simultaneous logarithmic perturbations of the solution and its gradient on the critical case.
\end{abstract}

\subjclass[2010]{35J60; 35B09.}
\keywords{$p$-Hessian equations, Liouville-type theorems, gradient terms, logarithmic perturbations}

\maketitle

\section{Introduction}

In this paper, let $n\geq2$, $1<p<n$ and $1\leq k\leq n$ and we investigate the nonexistence of positive $\Gamma_k$-admissible solutions to the following $p$-Hessian equation with a gradient term
\begin{equation}\label{1-th-main-1}
\sigma_k\left(-\{\partial_j(|\nabla u|^{p-2}u_i)\}\right)
=u^\alpha|\nabla u|^q
\quad\text{in }\mathbb R^n,
\end{equation}
where the case $pk<n$, $0<q\leq\frac{n(p-1)k}{n-k},\ \alpha\leq\frac{n(p-1)k-(n-k)q}{n-pk}$ holds or  the case $pk\geq n$, $\alpha\in\mathbb R$ and $q\geq0$ holds.
Equation \eqref{1-th-main-1} includes several important classes of elliptic equations.

For $q=0$, Liouville-type theorems for semilinear and quasilinear elliptic equations have been extensively studied. In their celebrated work, Gidas-Spruck \cite{GS1981} established the nonexistence of positive solutions to the Lane-Emden equation $-\Delta u=u^\alpha$ in the subcritical range $1<\alpha<\frac{n+2}{n-2}$ for $n\geq3$. Subsequently, Serrin-Zou \cite{SZ2002} established Cauchy-Liouville theorems and universal estimates for quasilinear elliptic equations and inequalities. For further developments in this direction, we refer the reader to \cite{Catino2026,L2025,Lu2026} and the references therein.
For the fully nonlinear elliptic inequality
\[
\sigma_k(-D^2u)\geq u^\alpha
\quad\text{in }\mathbb R^n,
\]
Phuc-Verbitsky \cite{Phuc2008} obtained nonexistence results by means of nonlinear potential theory. Later, Ou \cite{Ou2010} gave an alternative proof via integration by parts, exploiting the divergence structure of the $k$-Hessian operator. In particular, for $2k<n$, the above inequality admits no positive $\Gamma_k$-admissible solution whenever $\alpha\leq\frac{nk}{n-2k}$.
Recently, Chen-Hu-Wang \cite{CHW2025} investigated the nonexistence of positive admissible solutions to the $p$-Hessian inequality
\[
\sigma_k\left(-\{\partial_j(|\nabla u|^{p-2}u_i)\}\right)
\geq u^\alpha
\quad\text{in }\mathbb R^n.
\]
Exploiting the divergence-free property of the Newton tensors associated with the nonsymmetric matrix, they derived a recurrence formula through integration by parts and established the nonexistence of positive $\Gamma_k$-admissible solutions for $pk<n$ and
\[
\alpha\leq\frac{n(p-1)k}{n-pk}.
\]
For $pk\geq n$, they further obtained nonexistence results by means of the Newton-Maclaurin inequalities. Independently, Gao-Shi-Zhang \cite{GSZ2025} established the sharpness of the above exponent for the $p$-$k$-Hessian inequality by deriving local integral estimates and studying their asymptotic behavior.

When $q>0$, the interaction between the solution and its gradient introduces additional difficulties. For the semilinear elliptic equation
\[
-\Delta u=u^\alpha|\nabla u|^q
\quad\text{in }\mathbb R^n,
\]
Bidaut-V\'eron, Garc\'ia-Huidobro and V\'eron \cite{BGV2019} obtained local estimates and Liouville-type theorems by developing direct and
integral Bernstein methods. Recently, Ma-Wu \cite{MaWu2026} improved their results by establishing a differential identity and applying Young's inequality.
For the quasilinear elliptic inequality
\[
-\Delta_pu\geq u^\alpha|\nabla u|^q
\quad\text{in }\mathbb R^n,
\]
Chang-Hu-Zhang \cite{CHZ2022} established a Liouville-type theorem by means of integral estimates under the condition
\[
(n-p)\alpha+(n-1)q<n(p-1),
\]
where $n>2$, $1<p<n$ and $\alpha,q>0$.
For the quasilinear case, He-Hu-Wang \cite{HHW2026} investigated the local and global properties of positive solutions to
\[
-\Delta_pu=au^\alpha|\nabla u|^q
\]
on complete Riemannian manifolds. By employing the Nash-Moser iteration technique, they obtained Cheng-Yau type logarithmic gradient estimates and several Liouville type theorems. Under the same strict inequality, Guo-Zhang \cite{GZ2025} proved that every positive solution of the corresponding $p$-Laplacian inequality on a complete noncompact Riemannian manifold with nonnegative Ricci curvature is constant for $1<p<n$ and $\alpha,q\geq0$. Their proof combines a change of variables with cut-off estimates and does not require $\alpha+q>p-1$. Sun-Xiao-Xu \cite{SXX2022} established sharp Liouville-type results on complete noncompact Riemannian manifolds under suitable volume growth conditions, including the critical case in the Euclidean setting. For more general nonlinearities of the form $f(u)|\nabla u|^q$, we refer the reader to \cite{DFGQ2026,DSWZ2025,LZ2026,QSX2026}.

We first observe that the Newton-Maclaurin inequality yields
\[
-\Delta_pu\geq
\frac{n}{(C_n^k)^{1/k}}
u^{\frac{\alpha}{k}}|\nabla u|^{\frac qk}
\]
for any positive $\Gamma_k$-admissible solution of \eqref{1-th-main-1}. Consequently, a direct application of the corresponding nonexistence criterion for the $p$-Laplacian inequality leads to the condition
\[
(n-p)\alpha+(n-1)q\leq n(p-1)k.
\]
However, this reduction does not fully exploit the structure of the $p$-Hessian operator.

Motivated by the above results, it is natural to ask whether the nonexistence results of Chen-Hu-Wang \cite{CHW2025} can be extended to $p$-Hessian
equations involving gradient terms and how the admissible range of the exponent $\alpha$ depends on $q$ and $k$.
In the present paper, we extend the recurrence formula of Chen-Hu-Wang \cite[Lemma~3.1]{CHW2025} by introducing an additional integer index $l$. This enables us to estimate the boundary terms arising from integration by parts through a sequence of lower-order Hessian integrals. Combining this recurrence formula with suitable estimates for the Newton tensors, we establish a family of weighted integral estimates for the case $pk<n$. For $pk\geq n$, we show that every $\Gamma_k$-admissible function satisfies $-\Delta_{pk}u\geq0$ and derive the desired nonexistence result by a cut-off argument.

Our first main result is stated as follows.
\begin{thm}\label{1-Th-1}
Let $n\geq2$, $1<p<n$, and $1\leq k\leq n$.
If $pk<n$, the $p$-Hessian equation
\begin{equation}\notag
\sigma_k(-{\partial_j(|\nabla u|^{p-2}u_i)})= u^\alpha|\nabla u|^q\ \ \ {\rm in}\ \mathbb{R}^n
\end{equation}
has no positive $\Gamma_k$-admissible solution $u\in C^3(\mathbb{R}^n)$ provided
\begin{equation}\label{1-th-main-2}
 0<q\le\frac{nk(p-1)}{n-k},\ \
\alpha\le\frac{nk(p-1)-(n-k)q}{n-pk}.
\end{equation}
If $pk\geq n$, there is no positive $\Gamma_k$-admissible solution. In particular, the conclusion for \eqref{1-th-main-1} holds for every $\alpha\in\mathbb{R}$ and $q\geq0$.
\end{thm}

\begin{rem}\label{1-Re-1}
Regarding Theorem \ref{1-Th-1}, we note the following points:
\begin{enumerate}
\item[(i)]
For $pk<n$, the proof of Theorem \ref{1-Th-1} also applies to the differential inequality
\begin{equation}\label{1-R1-m1}
C_0\sigma_k(A)\geq u^\alpha|\nabla u|^q
\quad\text{in }\mathbb R^n,
\end{equation}
where $C_0>0$, provided that $|\nabla u|>0$ in $\mathbb R^n$ when $q>0$.
\item[(ii)]
It is worth noting that, when $k=1$, condition \eqref{1-th-main-2} agrees with the critical relation for the $p$-Laplacian inequality studied in \cite{CHZ2022,SXX2022,WYZ2026a,WYZ2026b}. Moreover, setting $q=0$ in the expression for the upper bound of $\alpha$ gives $\frac{n(p-1)k}{n-pk}$, which coincides with
the exponent obtained in \cite{CHW2025,GSZ2025}.
\item[(iii)]
For $pk<n$, the case $q=0$ follows from \cite[Theorem~1.1 and Remark~1.1]{CHW2025}. Hence, in the proof for $pk<n$, we restrict our attention to the case $q>0$. The case $pk\geq n$ is treated independently in Section~\ref{sec-pk-geq}.
\end{enumerate}
\end{rem}

As applications of Theorem~\ref{1-Th-1}, we obtain the following corollaries.

\begin{corr}\label{1-Co-1}
Under the assumptions of Theorem \ref{1-Th-1}, the conclusion remains valid if \eqref{1-th-main-1} is replaced by
\begin{equation}\label{1-C1-m1}
C_0\sigma_k\left(-\{\partial_j(|\nabla u|^{p-2}u_i)\}\right)=u^\alpha|\nabla u|^q\quad {\rm in }\ \mathbb R^n,
\end{equation}
where $C_0$ is a positive constant.
\end{corr}

\begin{corr}\label{1-Co-2}
Let $n\geq2$, $1<p<n$ and $1\leq l<k\leq n$. Consider the $p$-Hessian quotient equation
\begin{equation}\label{1-C2-m1}
\frac{\sigma_k\left(
-\{\partial_j(|\nabla u|^{p-2}u_i)\}\right)}
{\sigma_l\left(
-\{\partial_j(|\nabla u|^{p-2}u_i)\}\right)}
=u^\alpha|\nabla u|^q
\quad{\rm in }\ \mathbb R^n.
\end{equation}
If $pk<n$, equation \eqref{1-C2-m1} admits no positive $\Gamma_k$-admissible solution $u\in C^3(\mathbb R^n)$ provided
\begin{equation}\label{1-C2-m2}
0\leq q\leq\frac{n(p-1)(k-l)}{n-k},\ \ \alpha\leq\frac{n(p-1)(k-l)-(n-k)q}{n-pk}.
\end{equation}
If $pk\geq n$, the conclusion holds for any $\alpha\in\mathbb R$ and $q\geq0$.
\end{corr}

\begin{corr}\label{1-Co-3}
Let $n>2$, $1<p<n$ and $0\leq l<k\leq n$.
Set
\[
\mathcal A=-\Delta_pu I_n+\{\partial_j(|\nabla u|^{p-2}u_i)\}.
\]
Then the mixed $p$-Hessian quotient equation
\begin{equation}\label{1-C3-m1}
\frac{\sigma_k(\mathcal A)}{\sigma_l(\mathcal A)}=u^\alpha|\nabla u|^q\quad{\rm in }\ \mathbb R^n
\end{equation}
admits no positive solution $u\in C^3(\mathbb R^n)$ satisfying $\lambda(\mathcal A)\in\Gamma_k$ provided
\begin{equation}\label{1-C3-m2}
0\leq q\leq\frac{n(p-1)(k-l)}{n-1},\ \ \alpha\leq\frac{n(p-1)(k-l)-(n-1)q}{n-p}.
\end{equation}
\end{corr}

Recently, Kon'kov-Shishkov \cite{KS2024} investigated the nonexistence of nonnegative solutions to quasilinear elliptic inequalities with general nonlinearities. In particular, they considered the following logarithmic perturbation of the critical power nonlinearity
\[
-\Delta_p u\geq\frac{u^{\frac{n(p-1)}{n-p}}}{[\log(e+u^{-1})]^\beta}\quad\text{in }\mathbb R^n,
\]
and established the nonexistence of positive solutions for $\beta\leq1$. On the other hand, Ma-Wang \cite[Corollary~2.1]{MW2026} obtained a Liouville-type theorem for $k$-Hessian inequalities with a pure gradient term, including the critical exponent $\frac{nk}{n-k}$. Motivated by these results, we further investigate whether the nonexistence conclusion of Theorem~\ref{1-Th-1} remains valid under simultaneous
logarithmic perturbations of the solution and its gradient in the critical case. The following theorem gives an affirmative answer.
\begin{thm}\label{1-Th-2}
Let $n\geq 2$, $1<p<n$ and $1\leq k<\frac{n}{p}$. Suppose that $\alpha\geq 0$ and $q>0$ satisfy
\begin{equation}\label{2-Th-m1}
(n-pk)\alpha+(n-k)q=n(p-1)k.
\end{equation}
Let $\beta,\gamma\geq 0$ satisfy
\begin{equation}\label{2-Th-m2}
\beta+\gamma\leq 1.
\end{equation}
Then the equation
\begin{equation}\label{2-Th-m3}
\sigma_k\left(-\partial_j(|\nabla u|^{p-2}u_i)\right)
=\frac{u^\alpha|\nabla u|^q}{[\log(e+u^{-1})]^\beta[\log(e+|\nabla u|^{-1})]^\gamma}
\quad{\rm in }\ \mathbb R^n
\end{equation}
admits no positive $\Gamma_k$-admissible solution $u\in C^3(\mathbb R^n)$. Here the right-hand side of \eqref{2-Th-m3} is defined to be zero at points where $|\nabla u|=0$ by continuous extension.
\end{thm}

\begin{rem}
Under the critical condition \eqref{2-Th-m1}, Theorem \ref{1-Th-2} gives the nonexistence of positive $\Gamma_k$-admissible solutions to each of the
following equations:
\begin{align*}
\sigma_k(A)&=\frac{u^\alpha|\nabla u|^q}{\log(e+u^{-1})},\\
\sigma_k(A)&=\frac{u^\alpha|\nabla u|^q}{\log(e+|\nabla u|^{-1})},\\
\sigma_k(A)&=\frac{u^\alpha|\nabla u|^q}{\sqrt{\log(e+u^{-1})\log(e+|\nabla u|^{-1})}}.
\end{align*}
These correspond to $(\beta,\gamma)=(1,0)$, $(0,1)$ and $(\frac12,\frac12)$, respectively.
In particular, taking $\alpha=\beta=0$, we obtain the nonexistence of positive $\Gamma_k$-admissible solutions to the critical pure gradient equation
\[
\sigma_k(A)=\frac{|\nabla u|^{\frac{n(p-1)k}{n-k}}}{[\log(e+|\nabla u|^{-1})]^\gamma}
\quad\text{in }\mathbb R^n,
\]
where $0\leq\gamma\leq 1$.
\end{rem}

\section{Preliminaries}
\begin{defn}\label{2-De-1}
For any \(k = 1, 2, \dots, n\), the \(k\)-elementary symmetric polynomial is defined by
\begin{equation}\label{2-De-m1}
\sigma_k(\lambda) = \sum_{1 \le i_1 < i_2 < \cdots < i_k \le n} \lambda_{i_1}\lambda_{i_2}\cdots\lambda_{i_k},
\end{equation}
where \(\lambda = (\lambda_1, \dots, \lambda_n) \in \mathbb{R}^n\). For convenience, let \(\sigma_0(\lambda) = 1\) and \(\sigma_k(\lambda) = 0\) for \(k > n\).
\end{defn}
For the (asymmetric) matrix \(A = \{A_{ij}\}_{n \times n}\), denote its eigenvalues by \(\lambda(A) = (\lambda_1, \dots, \lambda_n)\) and define the \(k\)-Hessian operators by
\begin{equation}\label{2-De1-m2}
\sigma_k(A) = \sigma_k(\lambda(A)) = \sum_{1 \le i_1 < i_2 < \cdots < i_k \le n} \lambda_{i_1}\lambda_{i_2}\cdots\lambda_{i_k}.
\end{equation}
In fact, \(\sigma_k(A)\) is the sum of all \(k \times k\) principal minors of the matrix \(A\), that is
\begin{equation}\label{2-De1-m3}
\sigma_k(A) = \frac{1}{k!} \delta_{j_1  \cdots  j_k}^{i_1  \cdots  i_k}
A_{i_1 j_1} \cdots A_{i_k j_k}.
\end{equation}
Hence,
\begin{equation}\label{2-De1-m4}
T_{ij}^{k-1}=\frac{\partial \sigma_k(A)}{\partial A_{ij}}
= \frac{1}{(k-1)!}
\delta_{j_1  \cdots  j_{k-1}  j}^{i_1  \cdots  i_{k-1}  i}
A_{i_1 j_1} \cdots A_{i_{k-1} j_{k-1}}.
\end{equation}
We also set \(\sigma_0(A) = 1\) and \(\sigma_k(A) = 0\) for any \(k > n\) or \(k < 0\). Denote by \(\sigma_k(A|i)\) the symmetric function with \(A\) deleting the \(i\)-row and \(i\)-column and \(\sigma_k(A|ij)\) the symmetric function with \(A\) deleting the \(i\), \(j\)-rows and \(i\), \(j\)-columns. A function $u\in C^3(\mathbb R^n)$ is said to be
$\Gamma_k$-admissible if $A$ is well defined and $\lambda(A)\in\Gamma_k$ at every point in $\mathbb R^n$, where
\[
\Gamma_k=\{\lambda\in\mathbb R^n: \sigma_i(\lambda)>0,\ 1\leq i\leq k\}.
\]

The divergence-free property of Newton tensors plays an essential role in integration by parts. The following properties for the asymmetric matrix can be found in \cite{CHW2025,Gonzalez2006,PSV2006,Wang2009}:

\begin{prop}\label{2-P-1}
Let \(A = \{A_{ij}\}_{n \times n}\) be a general (asymmetric) matrix. If \(A_{ij} = A_{ij}(x) \in C^1(\mathbb{R}^n)\), and
\begin{equation}\label{2-P1-m1}
\frac{\partial}{\partial x_m} A_{ij} = \frac{\partial}{\partial x_j} A_{im}, \quad i, j, m = 1, 2, \dots, n,
\end{equation}
then we have for \(0\leq k \le n-1\)
\begin{equation}\label{2-P1-m2}
T_{ij,j}^k=\sum_{j=1}^n \frac{\partial}{\partial x_j}\left(\frac{\partial \sigma_{k+1}(A)}{\partial A_{ij}}\right) = 0.
\end{equation}
\end{prop}

\begin{prop}\label{2-P-2}
Assume \(A = \{A_{ij}\}_{n \times n}\) be a general (asymmetric) matrix, and \(1\le k \le n-1\), then we have
\begin{align}\label{2-P2-m1}
T_{ij}^{k}=& \sigma_{k}(A)\delta_{ij} - \sum_{m=1}^n \frac{\partial \sigma_{k}(A)}{\partial A_{im}} A_{jm}\notag\\
=&\sigma_{k}(A)\delta_{ij} -T_{im}^{k-1}A_{jm}.
\end{align}
Moreover, for $k=0,1,\dots,n-1$, we can have
\begin{equation}\label{2-P2-m2}
T_{ij}^{k}A_{ij}=(k+1)\sigma_{k+1}
\end{equation}
and
\begin{equation}\label{2-P2-m3}
T_{ii}^{k}=(n-k)\sigma_{k}.
\end{equation}
\end{prop}

We also recall the generalized Newton-Maclaurin inequality, whose proof can be found in \cite[Lemma~2.10]{Spruck2005} (see also \cite[Proposition~2.3]{CHW2025}).

\begin{prop}\label{2-P-3}
Let $A$ be an $n\times n$ matrix with real eigenvalues satisfying $\lambda(A)\in\Gamma_k$. For \(0 \le l < k \le n\), \(0 \le r < m \le k\) and \(r \le l\), we have
\[
\left[ \frac{\sigma_k(A)/C_n^k}{\sigma_l(A)/C_n^l} \right]^{\frac{1}{k-l}} \le \left[ \frac{\sigma_m(A)/C_n^m}{\sigma_r(A)/C_n^r} \right]^{\frac{1}{m-r}}.
\]
In particular, we have
\[
\sigma_k(A) \le \frac{C_n^k}{[C_n^m]^{\frac{k}{m}}} [\sigma_m(A)]^{\frac{k}{m}},
\]
\[
\frac{\sigma_k(A)}{\sigma_l(A)} \le \frac{C_n^k}{C_n^l} \frac{1}{[C_n^m]^{\frac{k-l}{m}}} [\sigma_m(A)]^{\frac{k-l}{m}}.
\]
\end{prop}

\section{Proof of Theorem \ref{1-Th-1}}
In this section, we first establish several auxiliary estimates for the Newton tensors and weighted Hessian integrals. We then prove Theorem~\ref{1-Th-1} by distinguishing the cases $pk<n$ and $pk\geq n$.

\subsection{Auxiliary estimates}
Assume $u\in C^3(\mathbb{R}^n)$ is a positive $\Gamma_k$-admissible solution to the problem \eqref{1-th-main-1}, then we prove Theorem \ref{1-Th-1} for this case.

Let $\eta$ be a cut-off function in $C^2(\mathbb{R}^n)$ satisfying
\begin{align}\label{3-1}
\begin{cases}
\eta=1,&x\in B_R,\\
0\leq\eta\leq1,&x\in\mathbb R^n,\\
\eta=0,&x\in\mathbb R^n\setminus B_{2R},\\
|\nabla\eta|\leq C/R,&
\end{cases}
\end{align}
where $B_R$ denotes a ball in $\mathbb{R}^n$ centered at the origin with radius $R$.

Denote $A=\{A_{ij}\}$, where $A_{ij}=-\partial_j(|\nabla u|^{p-2}u_i)$. Throughout this section, we write
\[
U_R=B_{2R}\setminus B_R.
\]
Unless otherwise specified, all integrals are taken over $\mathbb R^n$, and repeated indices are summed.

\begin{lem}\label{3-Le-1}
For any integer $s$ and the matrix $A=A_{ij}\in\Gamma_k$, where $0\leq s\leq k-1$ and $A_{ij}=-\partial_j(|\nabla u|^{p-2}u_i)$, we have
\begin{equation}\label{3-L1-m1}
0<T_{ij}^su_iu_j\leq\frac{k(n-s)}{n(k-s)}\sigma_s|\nabla u|^2,
\end{equation}
where $|\nabla u|>0$.
Moreover, by Chen-Hu-Wang \cite{CHW2025}, for any function $\varphi\in C^1(\mathbb{R}^n)$, we have
\begin{equation}\label{3-L1-m2}
|T_{ij}^su_i\varphi_j|\leq C(n,p)\sigma_s|\nabla u||\nabla \varphi|.
\end{equation}
\end{lem}

\proof
It is easy to see that the inequality \eqref{3-L1-m1} always holds when $s=0$. In what follows, all the proofs are carried out under the condition $1\leq s\leq k-1$.
Now, we first prove the lower bound for $T_{ij}^su_iu_j$.
By Proposition \ref{2-P-2}, it follows that
\[
T^s=(\frac{\partial\sigma_{s+1}(A)}{\partial A_{ij}})=\sigma_s I-\sigma_{s-1}A^T+\sigma_{s-2}(A^T)^2+\cdots+(-1)^s(A^T)^s.
\]
By denoting $g_{ij}=|\nabla u|^{p-2}\left[\delta_{ij}+(p-2)\frac{u_iu_j}{|\nabla u|^2}\right]$, and since $A_{ij}=g_{im}(-u_{mj})$, we can obtain
\[
\begin{aligned}
g^{\frac{1}{2}}A^Tg^{-\frac{1}{2}}
&=g^{\frac{1}{2}}(-D^2u)gg^{-\frac{1}{2}}\\
&=g^{\frac{1}{2}}(-D^2u)g^{\frac{1}{2}}.
\end{aligned}
\]
Hence $g^{\frac{1}{2}}A^Tg^{-\frac{1}{2}}$ is symmetric with the same eigenvalues $\lambda(A^T)=(\lambda_1,\ldots,\lambda_n)$. It is easy to see that $g^{\frac{1}{2}}T^sg^{-\frac{1}{2}}$ is also symmetric and we can obtain its eigenvalues are $(\sigma_s(\lambda|1),\sigma_s(\lambda|2),\cdots,\sigma_s(\lambda|n))$, that is, there exists an orthogonal matrix $P$ such that
\begin{align}\label{3-L1-p1}
&P^Tg^{\frac{1}{2}}T^sg^{-\frac{1}{2}}P=
\begin{pmatrix}
\sigma_s(\lambda|1)&&&\\
&\sigma_s(\lambda|2)&&\\
&&\ddots&\\
&&&\sigma_s(\lambda|n)
\end{pmatrix}.
\end{align}
Since $\lambda(A)\in\Gamma_k$, it follows from the ellipticity of the elementary symmetric functions and the deletion property of the G{\aa}rding cone \cite[Proposition~1.1]{CNS1985} \cite[Lemma~2.6]{Guan2013} that
\begin{align}\label{3-L1-p2}
\sigma_s(\lambda(A)|i)>0,
\qquad 0\leq s\leq k-1,\quad 1\leq i\leq n.
\end{align}
In particular, when $s\geq1$, $\lambda(A)|i\in\Gamma_{k-1}$ holds.
Moreover, since
\[
g\nabla u=(p-1)|\nabla u|^{p-2}\nabla u,
\]
it follows that \(\nabla u\) is an eigenvector of \(g\), and hence
\[
\begin{aligned}
T_{ij}^su_i u_j
&=(\nabla u)^TT^s\nabla u\\
&=\sqrt{p-1}|\nabla u|^{\frac{p-2}{2}}\frac{1}{\sqrt{p-1}}|\nabla u|^{-\frac{p-2}{2}}(\nabla u)^TT^s\nabla u\\
&=(g^{\frac{1}{2}}\nabla u)^TT^sg^{-\frac{1}{2}}\nabla u\\
&=(\nabla u)^T(g^{\frac{1}{2}}T^sg^{-\frac{1}{2}})\nabla u.
\end{aligned}
\]
Consequently, \(g^{\frac{1}{2}}T^sg^{-\frac{1}{2}}\) is a symmetric positive definite matrix.
Then we conclude that
\begin{align}\label{3-L1-p3}
T_{ij}^su_i u_j=&(\nabla u)^TP(P^Tg^{\frac{1}{2}}T^sg^{-\frac{1}{2}}P)P^T\nabla u\notag\\
=&
\begin{pmatrix}
\widetilde u_1\cdots\widetilde u_n
\end{pmatrix}
\begin{pmatrix}
\sigma_s(\lambda|1)&&\\
&\ddots&\\
&&\sigma_s(\lambda|n)
\end{pmatrix}
\begin{pmatrix}
\widetilde u_1\\
\vdots\\
\widetilde u_n
\end{pmatrix}\notag\\
=&\sum_{i=1}^n\sigma_s(\lambda|i)\widetilde u_i^2\notag\\
\geq&\min_{1\leq i\leq n}\{\sigma_s(\lambda|i)\}
\sum_{i=1}^n\widetilde u_i^2\notag\\
=&\min_{1\leq i\leq n}\{\sigma_s(\lambda|i)\}|\nabla u|^2\notag\\
>&0,
\end{align}
where
\[
\begin{pmatrix}
\widetilde u_1\\
\widetilde u_2\\
\vdots\\
\widetilde u_n
\end{pmatrix}
=P^T
\begin{pmatrix}
u_1\\
u_2\\
\vdots\\
u_n
\end{pmatrix}
\]
and
\[
\sum_{i=1}^n\widetilde u_i^2
=\sum_{i=1}^nu_i^2
=|\nabla u|^2.
\]

Next, we proceed to prove the upper bound in the inequality \eqref{3-L1-m1}. Since the equality
 \begin{equation}\label{3-L1-p4}
\sigma_j(\lambda)=\sigma_j(\lambda|i)+\lambda_i\sigma_{j-1}(\lambda|i),
\end{equation}
where $1\leq j\leq n$, we distinguish two cases according to the sign of $\lambda_i$.

$(i)$
if \(\lambda_i\geq0\), the equality \eqref{3-L1-p4} yields
\begin{align}\notag
\sigma_s(\lambda|i)&\leq\sigma_s(\lambda)\notag\\
&\leq\frac{k(n-s)}{n(k-s)}\sigma_s(\lambda)\notag.
\end{align}

$(ii)$
if \(\lambda_i<0\), under the condition that $\lambda(A)\in\Gamma_k$ and $\lambda(A)|i\in\Gamma_{k-1}$, it follows that
 \[
0<\sigma_k(\lambda)=\sigma_k(\lambda|i)+\lambda_i\sigma_{k-1}(\lambda|i),
\]
which is equivalent to
 \begin{equation}\label{3-L1-p5}
-\lambda_i<
\frac{\sigma_k(\lambda|i)}
{\sigma_{k-1}(\lambda|i)},
\end{equation}
where $k<n$.
Moreover, since $\lambda_i<0$ and $\sigma_{k-1}(\lambda|i)>0$, we have
\[
\sigma_k(\lambda|i)
=\sigma_k(\lambda)
-\lambda_i\sigma_{k-1}(\lambda|i)>0.
\]
Together with $\lambda|i\in\Gamma_{k-1}$, this implies that $k<n$ and $\lambda|i\in\Gamma_k$. Hence, applying Proposition~\ref{2-P-3} to the $(n-1)$-dimensional vector $\lambda|i$, we obtain
\begin{equation}\label{3-L1-p6}
\frac{\sigma_k(\lambda|i)}{\sigma_{k-1}(\lambda|i)}\leq\frac{s(n-k)}{k(n-s)}\frac{\sigma_s(\lambda|i)}{\sigma_{s-1}(\lambda|i)}.
\end{equation}
Combining \eqref{3-L1-p5} with \eqref{3-L1-p6}, we obtain
\[
\begin{aligned}
\sigma_s(\lambda)
&=\sigma_s(\lambda|i)
+\lambda_i\sigma_{s-1}(\lambda|i)\\
&\geq
\left(1-\frac{s(n-k)}{k(n-s)}\right)
\sigma_s(\lambda|i)\\
&=\frac{n(k-s)}{k(n-s)}
\sigma_s(\lambda|i).
\end{aligned}
\]
Therefore, we conclude that
 \begin{equation}\label{3-L1-p7}
\sigma_s(\lambda|i)\leq\frac{k(n-s)}{n(k-s)}\sigma_s(\lambda).
\end{equation}
Substituting \eqref{3-L1-p7} into \eqref{3-L1-p3}, we can deduce that
\begin{align}\notag
T_{ij}^su_iu_j=&\sum_{i=1}^n\sigma_s(\lambda|i)\widetilde u_i^2\notag\\
\leq&\frac{k(n-s)}{n(k-s)}\sum_{i=1}^n\sigma_s(\lambda)\widetilde u_i^2\notag\\
\leq&\frac{k(n-s)}{n(k-s)}\sigma_s(\lambda)|\nabla u|^2.
\end{align}
It remains to prove \eqref{3-L1-m2}. Since $g^{1/2}T^sg^{-1/2}$ is symmetric and positive definite, it follows from \eqref{2-P2-m3} that
\[
\begin{aligned}
\|g^{1/2}T^sg^{-1/2}\|
&\leq\operatorname{tr}(g^{1/2}T^sg^{-1/2})\\
&=\operatorname{tr}(T^s)\\
&=(n-s)\sigma_s.
\end{aligned}
\]
Moreover, by the definition of $g$, we have
\[
\|g^{1/2}\|\|g^{-1/2}\|
=\left(
\frac{\max\{1,p-1\}}{\min\{1,p-1\}}
\right)^{1/2}.
\]
Consequently,
\begin{align*}
|T_{ij}^su_i\varphi_j|
\leq{}&\|T^s\||\nabla u||\nabla\varphi|\\
\leq{}&\|g^{-1/2}\|
\|g^{1/2}T^sg^{-1/2}\|
\|g^{1/2}\||\nabla u||\nabla\varphi|\\
\leq{}&C(n,p)\sigma_s|\nabla u||\nabla\varphi|.
\end{align*}
This completes the proof.

To account for the gradient term on the right-hand side of \eqref{1-th-main-1}, we extend the recurrence formula of Chen-Hu-Wang \cite[Lemma 3.1]{CHW2025} by introducing an additional integer index $l$. This allows us to retain the gradient terms needed in the subsequent integral estimates.

For $\delta\geq0$, $\theta>n+k$, and integers $0\leq l\leq k$ and $0\leq s\leq k- l$, we introduce the following quantities:
\[
\begin{aligned}
B_s^{( l)}
&=\int\sigma_{k- l-s}|\nabla u|^{ps+(p-1) l}u^{-\delta-s}\eta^{\theta- l},\\M_s^{( l)}
&=\int T_{ij}^{k- l-s}u_i u_j|\nabla u|^{ps+(p-1) l-2}u^{-\delta-s}\eta^{\theta- l},\\E_s^{( l)}
&=\int T_{ij}^{k- l-s}u_i\eta_j|\nabla u|^{ps+(p-1) l-2}u^{-\delta-s+1}\eta^{\theta- l-1},
\end{aligned}
\]
where $M_s^{( l)}$ is defined for $s+ l\geq1$ and $E_s^{( l)}$ for $s\geq1$. For convenience, we set $M_0^{(0)}=0$.

For $s=0,1,\cdots, k- l$, we further define
\begin{align}\notag
b_s^{( l)}&=\frac{(p-1)k+s}{p-1}\prod_{j=1}^{s}\frac{(p-1)(\delta+j-1)}{pj+(p-1) l},\notag\\
m_s^{( l)}&=\frac{ps+(p-1) l}{(p-1)k+s}b_s^{( l)},
\end{align}
and
\begin{equation}
c_{s+1}^{( l)}=\frac{(p-1)(\theta- l)}{(p-1)k+s}b_s^{( l)},\ \ s=0,1,\cdots, k-l-1,
\end{equation}
with the convention that an empty product equals one.

\begin{lem}\label{3-Le-2}
For $0\leq l\leq k-1$ and $0\leq s\leq k-l-1$, we have
\begin{equation}\label{3-L2-rec}
m_s^{(l)}M_s^{(l)}=m_{s+1}^{(l)}M_{s+1}^{(l)}+b_s^{(l)}B_s^{(l)}-c_{s+1}^{(l)}E_{s+1}^{(l)}.
\end{equation}
Consequently,
\begin{equation}\label{3-L2-sum}
kB_0^{(l)}-l M_0^{(l)}+\sum_{s=1}^{k-l}b_s^{(l)}B_s^{(l)}=\sum_{s=1}^{k-l}c_s^{(l)}E_s^{(l)}.
\end{equation}
\end{lem}

\proof
Fix $l\in\{0,1,\ldots,k-1\}$. For $s+l\geq1$, multiplying \eqref{2-P2-m1}, with $k$ replaced by $k-l-s$, by $u_i u_j$ and using the above identity, we obtain
\begin{align}\label{3-L2-ap1}
T_{ij}^{k-l-s}u_i u_j=&\sigma_{k-l-s}|\nabla u|^2-T_{im}^{k-l-s-1}A_{jm}u_i u_j\\
=&\sigma_{k-l-s}|\nabla u|^2+\frac{p-1}2T_{im}^{k-l-s-1}u_i|\nabla u|^{p-2}\partial_m(|\nabla u|^2).
\end{align}
Integrating by parts over $\mathbb R^n$, we obtain
\begin{align}\notag
&(k-l-s)B_s^{(l)}\notag\\
=&(k-l-s)\int\sigma_{k-l-s}|\nabla u|^{ps+(p-1)l}u^{-\delta-s}\eta^{\theta-l}\notag\\
=&-\int T_{ij}^{k-l-s-1}\partial_j\left(|\nabla u|^{p-2}u_i\right)|\nabla u|^{ps+(p-1)l}u^{-\delta-s}\eta^{\theta-l}\notag\\
=&\int T_{ij}^{k-l-s-1}|\nabla u|^{p-2}u_i\partial_j\left(|\nabla u|^{ps+(p-1)l}u^{-\delta-s}\eta^{\theta-l}\right)\notag\\
=&\frac{ps+(p-1)l}2\int T_{ij}^{k-l-s-1}|\nabla u|^{p-2}u_i\partial_j(|\nabla u|^2)|\nabla u|^{ps+(p-1)l-2}u^{-\delta-s}\eta^{\theta-l}\notag\\
&-(\delta+s)\int T_{ij}^{k-l-s-1}|\nabla u|^{p-2}u_i|\nabla u|^{ps+(p-1)l}u^{-\delta-s-1}u_j\eta^{\theta-l}\notag\\
&+(\theta-l)\int T_{ij}^{k-l-s-1}|\nabla u|^{p-2}u_i|\nabla u|^{ps+(p-1)l}u^{-\delta-s}\eta^{\theta-l-1}\eta_j\notag\\
=&\frac{ps+(p-1)l}{p-1}\int\left[\frac{p-1}2T_{ij}^{k-l-s-1}u_i|\nabla u|^{p-2}\partial_j(|\nabla u|^2)\right]|\nabla u|^{ps+(p-1)l-2}u^{-\delta-s}\eta^{\theta-l}\notag\\
&-(\delta+s)\int T_{ij}^{k-l-s-1}u_i u_j|\nabla u|^{p(s+1)+(p-1)l-2}u^{-\delta-(s+1)}\eta^{\theta-l}\notag\\
&+(\theta-l)\int T_{ij}^{k-l-s-1}u_i\eta_j|\nabla u|^{p(s+1)+(p-1)l-2}u^{-\delta-(s+1)+1}\eta^{\theta-l-1}\notag\\
=&\frac{ps+(p-1)l}{p-1}\int\left(T_{ij}^{k-l-s}u_i u_j-\sigma_{k-l-s}|\nabla u|^2\right)|\nabla u|^{ps+(p-1)l-2}u^{-\delta-s}\eta^{\theta-l}\notag\\
&-(\delta+s)M_{s+1}^{(l)}+(\theta-l)E_{s+1}^{(l)}\notag\\
=&\frac{ps+(p-1)l}{p-1}\int T_{ij}^{k-l-s}u_i u_j|\nabla u|^{ps+(p-1)l-2}u^{-\delta-s}\eta^{\theta-l}\notag\\
&-\frac{ps+(p-1)l}{p-1}\int\sigma_{k-l-s}|\nabla u|^{ps+(p-1)l}u^{-\delta-s}\eta^{\theta-l}-(\delta+s)M_{s+1}^{(l)}+(\theta-l)E_{s+1}^{(l)}\notag\\
=&\frac{ps+(p-1)l}{p-1}M_s^{(l)}-\frac{ps+(p-1)l}{p-1}B_s^{(l)}-(\delta+s)M_{s+1}^{(l)}+(\theta-l)E_{s+1}^{(l)}\notag\\
=&\frac{ps+(p-1)l}{p-1}\left(M_s^{(l)}-B_s^{(l)}\right)-(\delta+s)M_{s+1}^{(l)}+(\theta-l)E_{s+1}^{(l)}.
\end{align}
Hence, upon collation, the proof of Lemma \ref{3-Le-2} is completed.

As a consequence of Lemmas \ref{3-Le-1} and \ref{3-Le-2}, we obtain the following weighted integral estimates.

\begin{corr}\label{3-Co-2}
Let $u\in C^3(\mathbb R^n)$ be a positive $\Gamma_k$-admissible function satisfying $|\nabla u|>0$ in $\mathbb R^n$, and let $\eta$ be a cut-off function satisfying \eqref{3-1}. Then for any $\delta\geq0$ and $\theta>n+k$, there exists a positive constant $C$, independent of $u$ and $R$, such that
\begin{align}\label{3-L2-m1}
\int\sigma_k u^{-\delta}\eta^\theta
\leq\frac{C}{R^k}\int_{U_R}u^{-\delta}|\nabla u|^{(p-1)k}\eta^{\theta-k}.
\end{align}
Moreover, if $\delta>0$, then
\begin{equation}\label{3-L2-m2}
\delta\int u^{-\delta-1}|\nabla u|^{(p-1)k+1}\eta^\theta
\leq\frac{C}{R}
\int_{U_R}u^{-\delta}|\nabla u|^{(p-1)k}\eta^{\theta-k},
\end{equation}
and for any $0\leq s\leq k$, we have
\begin{equation}\label{3-C3-m1}
\int\sigma_{k-s}|\nabla u|^{ps}u^{-\delta-s}\eta^\theta
\leq\frac{C}{R^k}
\int_{U_R}u^{-\delta}|\nabla u|^{(p-1)k}\eta^{\theta-k},
\end{equation}
where the constant $C$ in \eqref{3-C3-m1} may depend
on $\delta$.
\end{corr}

\begin{proof}
For $1\leq l\leq k-1$, it follows from
\eqref{3-L1-m1} that
\begin{align*}
kB_0^{(l)}-lM_0^{(l)}
&\geq\left(k-\frac{k(n-k+l)}{n}\right)B_0^{(l)}\\
&=\frac{k(k-l)}{n}B_0^{(l)}>0.
\end{align*}
Clearly, the above inequality also holds for $l=0$. On the other hand, by the definitions of $b_s^{(l)}$ and $c_{s+1}^{(l)}$, we have
\begin{align*}
c_{s+1}^{(l)}
=&\frac{(p-1)(\theta-l)}{(p-1)k+s}b_s^{(l)}\\
=&\frac{(p-1)(\theta-l)}{(p-1)k+s}\prod_{j=1}^{s}\frac{pj+(p-1)(l+1)}{pj+(p-1)l}b_s^{(l+1)}\\
\leq&Cb_s^{(l+1)}.
\end{align*}
Combining the above inequalities with \eqref{3-L2-sum} and applying \eqref{3-L1-m2} and \eqref{3-1}, we obtain
\begin{align}\label{3-C3-rec}
\sum_{s=0}^{k-l}b_s^{(l)}B_s^{(l)}\leq{}&C\left[kB_0^{(l)}-lM_0^{(l)}+\sum_{s=1}^{k-l}b_s^{(l)}B_s^{(l)}\right]\notag\\
=&C\sum_{s=1}^{k-l}c_s^{(l)}E_s^{(l)}\notag\\
\leq&C\sum_{s=1}^{k-l}c_s^{(l)}|E_s^{(l)}|\notag\\
=&C\sum_{s=0}^{k-l-1}c_{s+1}^{(l)}|E_{s+1}^{(l)}|\notag\\
\leq&C\sum_{s=0}^{k-l-1}c_{s+1}^{(l)}\int|T_{ij}^{k-l-s-1}u_i\eta_j||\nabla u|^{p(s+1)+(p-1)l-2}u^{-\delta-s}\eta^{\theta-l-1}\notag\\
\leq&C\sum_{s=0}^{k-l-1}c_{s+1}^{(l)}\int\sigma_{k-l-s-1}|\nabla\eta||\nabla u|^{p(s+1)+(p-1)l-1}u^{-\delta-s}\eta^{\theta-l-1}\notag\\
\leq&\frac{C}{R}\sum_{s=0}^{k-l-1}b_s^{(l+1)}\int_{U_R}\sigma_{k-l-s-1}|\nabla u|^{ps+(p-1)(l+1)}u^{-\delta-s}\eta^{\theta-l-1}.
\end{align}
Since $b_s^{(l+1)}\geq0$ and all the integrands on the right-hand side of \eqref{3-C3-rec} are nonnegative, it follows from the definition of $B_s^{(l+1)}$ that
\[
\sum_{s=0}^{k-l}b_s^{(l)}B_s^{(l)}
\leq\frac{C}{R}
\sum_{s=0}^{k-l-1}b_s^{(l+1)}B_s^{(l+1)}.
\]
When $k=1$, the desired estimate follows directly from \eqref{3-C3-rec} with $l=0$. For $k\geq2$, we iterate the preceding inequality for $l=0,1,\ldots,k-2$.
\begin{align}\label{3-C3-sum}
\sum_{s=0}^{k}b_s^{(0)}B_s^{(0)}={}&\sum_{s=0}^{k}b_s^{(0)}\int\sigma_{k-s}|\nabla u|^{ps}u^{-\delta-s}\eta^\theta\notag\\
\leq&\frac{C}{R}\sum_{s=0}^{k-1}b_s^{(1)}B_s^{(1)}\notag\\
\leq&\cdots\notag\\
\leq&\frac{C}{R^k}b_0^{(k)}\int_{U_R}\sigma_0u^{-\delta}|\nabla u|^{(p-1)k}\eta^{\theta-k}\notag\\
\leq&\frac{C}{R^k}\int_{U_R}u^{-\delta}|\nabla u|^{(p-1)k}\eta^{\theta-k},
\end{align}
where we have used the facts that $b_0^{(k)}=k$ and $\sigma_0=1$. Since $b_0^{(0)}=k>0$ for every $\delta\geq0$, retaining the term corresponding to $s=0$ on the left-hand side of \eqref{3-C3-sum} yields \eqref{3-L2-m1}.

Moreover, for $\delta>0$, it follows from the definition of $b_s^{(0)}$ that
\[
b_s^{(0)}>0,\qquad 0\leq s\leq k.
\]
In view of the $\Gamma_k$-admissibility of $u$, all the terms on the left-hand side of \eqref{3-C3-sum} are nonnegative. Hence, for any $0\leq s\leq k$, retaining the corresponding term yields \eqref{3-C3-m1}.

It remains to prove \eqref{3-L2-m2}. Taking $l=k-1$ in \eqref{3-C3-rec} and observing that
\[
b_1^{(k-1)}=\frac{(p-1)k+1}{p-1}
\frac{(p-1)\delta}{p+(p-1)(k-1)}
=\delta,
\]
we obtain
\begin{align*}
\delta\int u^{-\delta-1}|\nabla u|^{(p-1)k+1}\eta^\theta\leq&\delta\int u^{-\delta-1}|\nabla u|^{(p-1)k+1}\eta^{\theta-k+1}\\
=&b_1^{(k-1)}B_1^{(k-1)}\\\leq{}&b_0^{(k-1)}B_0^{(k-1)}+b_1^{(k-1)}B_1^{(k-1)}\\
\leq&\frac{C}{R}\int_{U_R}u^{-\delta}|\nabla u|^{(p-1)k}\eta^{\theta-k},
\end{align*}
where the first inequality follows from the fact that $0\leq\eta\leq1$ and $k\geq1$. This completes the proof.
\end{proof}

\begin{rem}\label{3-Re-1}
Taking $s=k$ and $\delta=(p-1)k$ in \eqref{3-C3-m1} and recalling that $\sigma_0=1$, we obtain
\begin{align}\label{3-R1-m1}
\int\left(\frac{|\nabla u|}{u}\right)^{pk}\eta^\theta={}&\int|\nabla u|^{pk}u^{-(p-1)k-k}\eta^\theta\notag\\
\leq&\frac{C}{R^k}\int_{U_R}u^{-(p-1)k}|\nabla u|^{(p-1)k}\eta^{\theta-k}\notag\\
=&\frac{C}{R^k}\int_{U_R}\left(\frac{|\nabla u|}{u}\right)^{(p-1)k}\eta^{\theta-k}.
\end{align}
This estimate will be used in the proof of Theorem~\ref{1-Th-2}.
\end{rem}

\subsection{The case $1\leq k<\frac{n}{p}$}
Suppose that $1\leq k<\frac{n}{p}$ and \eqref{1-th-main-2} holds. Assume, by contradiction, that \eqref{1-th-main-1} admits a positive $\Gamma_k$-admissible solution $u\in C^3(\mathbb R^n)$.
Since $q>0$ and
\[
0<\sigma_k(A)=u^\alpha|\nabla u|^q,
\]
we have $|\nabla u|>0$ in $\mathbb R^n$.We distinguish the following three cases.

\medskip
\noindent
\textbf{Case 1.}
$0<q\leq K$ and $\alpha+q\leq K$.

\medskip
For this case, we choose $\delta=K+n(K-\alpha-q)$ where $K=(p-1)k$, then it is easy to check that $\delta\geq K>0$.
Let
\begin{align}\label{1-T1-p1}
I=&\int_{U_R}u^{-\delta}|\nabla u|^K\eta^{\theta-k},\notag\\
X=&\int_{\mathbb R^n}u^{\alpha-\delta}|\nabla u|^q\eta^\theta,\notag\\
Y=&\int_{\mathbb R^n}u^{-\delta-1}|\nabla u|^{K+1}\eta^\theta.
\end{align}
By Corollary \ref{3-Co-2}, the inequalities \eqref{3-L2-m1} and \eqref{3-L2-m2} can be written as
\begin{equation}\label{1-T1-p2}
R^{k}X\leq CI,\ \ RY\leq CI.
\end{equation}
Applying the Bishop-Gromov volume comparison theorem and $\varepsilon$-Young inequality  with conjugate exponents $\left(\frac Dn,\frac D{K+n(K-q)},D\right)$ where $D=1+n+K+n(K-q)$ and $\varepsilon>0$ small enough, for $\theta\geq kD$, we get
\begin{align}\label{1-T1-p3}
I=&\int_{U_R}\left(R^ku^{\alpha-\delta}|\nabla u|^q\eta^\theta\right)^{\frac nD}\left(Ru^{-\delta-1}|\nabla u|^{K+1}\eta^\theta\right)^{\frac{K+n(K-q)}D}
\left(R^{-kn-K-n(K-q)}\eta^{\theta-kD}\right)^{\frac1D}\notag\\
\leq&\varepsilon R^k\int_{U_R}u^{\alpha-\delta}|\nabla u|^q\eta^\theta+\varepsilon R\int_{U_R}u^{-\delta-1}|\nabla u|^{K+1}\eta^\theta+C(\varepsilon)R^{-kn-K-n(K-q)}\int_{U_R}\eta^{\theta-kD}\notag\\
\leq&\varepsilon(R^kX+RY)+C(\varepsilon)R^{n-kn-K-n(K-q)}.
\end{align}
Substituting \eqref{1-T1-p2} into \eqref{1-T1-p3}, we obtain
\begin{equation}\label{1-T1-p4}
(1-\varepsilon)I\leq C(\varepsilon)R^{n-kn-K-n(K-q)}.
\end{equation}
Combining \eqref{3-L2-m1} with \eqref{1-T1-p4}, we obtain
\begin{align}\label{1-T1-p5}
\int_{B_R}u^{\alpha-\delta}|\nabla u|^q&=\int_{B_R}\sigma_k(A)u^{-\delta}\notag\\
&\leq X\leq \frac C{R^k}I\notag\\
&\leq CR^{n(1-k)-pk-n(K-q)}.
\end{align}
Letting $R\to+\infty$, we obtain
\[
\int_{B_1}u^{\alpha-\delta}|\nabla u|^q=0,
\]
which contradicts the fact that $u>0$ and $|\nabla u|>0$ in $\mathbb R^n$.

\medskip
\noindent
\textbf{Case 2.}
$K<q\leq\frac{nK}{n-k}$ and $\alpha\leq0$.

\medskip
Choose
\[
\delta=-\frac{K\alpha}{q-K}\geq0
\]
and
\[
\theta>\max\left\{n+k,\frac{kq}{q-K}\right\}.
\]
In this subcase, we separately handle the following two ranges of \(q\):

$(i)$ In the range $(p-1)k<q<\dfrac{n(p-1)k}{n-k}$,
by \eqref{3-L2-m1} and $\varepsilon$-Young inequality with exponent pair $\left(\frac qK,\frac q{q-K}\right)$ where $\varepsilon>0$ small enough, for $\theta>\frac{kq}{q-K}$,
\begin{align}\label{1-T2-p2}
\int u^{\alpha-\delta}|\nabla u|^q\eta^\theta\leq&\frac C{R^k}\int_{U_R}u^{-\delta}|\nabla u|^K\eta^{\theta-k}\notag\\
\leq&\varepsilon\int_{U_R}u^{\alpha-\delta}|\nabla u|^q\eta^\theta+C(\varepsilon)R^{-\frac{kq}{q-K}}\int_{U_R}\eta^{\left(\frac{q-K}q\theta-k\right)\frac q{q-K}}\notag\\
\leq& \varepsilon\int u^{\alpha-\delta}|\nabla u|^q\eta^\theta+C(\varepsilon)R^{-\frac{kq}{q-K}}\int_{U_R}\eta^{\theta-\frac{kq}{q-K}},
\end{align}
that is,
\begin{equation}\label{1-T2-p1}
\int u^{\alpha-\delta}|\nabla u|^q\eta^\theta\leq CR^{-\frac{kq}{q-K}}\int_{U_R}\eta^{\theta-\frac{kq}{q-K}}.
\end{equation}
By the Bishop-Gromov volume comparison theorem,
\begin{equation}\label{1-T2-p3}
\int u^{\alpha-\delta}|\nabla u|^q\eta^\theta
\leq CR^{n-\frac{kq}{q-K}}.
\end{equation}
In view of $q<\frac{nK}{n-k}$, one has $n-\frac{kq}{q-K}<0$, which yields a contradiction as $R\to+\infty$.

$(ii)$ At the critical value $q=\dfrac{n(p-1)k}{n-k}$, we have
\[
n-\frac{kq}{q-K}=0.
\]
By the same argument as in \eqref{1-T2-p3}, we obtain
\begin{equation}\label{1-T2-p4}
\int_{B_R}u^{\alpha-\delta}|\nabla u|^q\leq C.
\end{equation}
Hence, by the monotone convergence theorem,
\[
u^{\alpha-\delta}|\nabla u|^q\in L^1(\mathbb{R}^n).
\]
In particular,
\begin{equation}\label{1-T2-p5}
\int_{U_R}u^{\alpha-\delta}|\nabla u|^q\longrightarrow 0,
\ \ R\to+\infty.
\end{equation}
By H\"{o}lder inequality with exponent pair $\left(\frac qK,\frac q{q-K}\right)$,
\begin{align}\label{1-T2-p6}
\int_{U_R}u^{-\delta}|\nabla u|^K\eta^{\theta-k}&\leq\left(\int_{U_R}u^{\alpha-\delta}|\nabla u|^q\eta^\theta\right)^{K/q}\left(\int_{U_R}\eta^{\theta-\frac{kq}{q-K}}\right)^{(q-K)/q}\notag\\
&\leq CR^{n(q-K)/q}\left(\int_{U_R}u^{\alpha-\delta}|\nabla u|^q\eta^\theta\right)^{K/q}\notag\\
&\leq CR^{n(q-K)/q}\left(\int_{U_R}u^{\alpha-\delta}|\nabla u|^q\right)^{K/q}
\end{align}
Combining \eqref{3-L2-m1} with \eqref{1-T2-p6}
and recalling that $q=\frac{nK}{n-k}$, we obtain
\begin{align}\label{1-T2-p7}
\int_{B_R}u^{\alpha-\delta}|\nabla u|^q&\leq\int u^{\alpha-\delta}|\nabla u|^q\eta^\theta\notag\\
&\leq C\left(\int_{U_R}u^{\alpha-\delta}|\nabla u|^q\right)^{K/q},
\end{align}
which yields a contradiction as $R\to+\infty$ in view of \eqref{1-T2-p5}.

\medskip
\noindent
\textbf{Case 3.}
$\alpha+q>K$ and $\alpha>0$.

\medskip
Let
\begin{equation}
0<\delta<\min\left\{K,\frac{\alpha+q-K}{1+|q-K|}\right\}
\end{equation}
and
\[
\theta>\max\left\{n+k,\ k(K+1),\ \frac{kD}{\alpha+(1+\delta)(q-K)}\right\},
\]
where $D=(K+1)\alpha+(1+\delta)q$.
For convenience, we write
\[
\Lambda=\frac{k(p\alpha+q)}{\alpha+q-K}.
\]
Then
$0<\delta<K$ and $\Lambda\geq n$, and
\[
\Lambda-n=\frac{nK-(n-pk)\alpha-(n-k)q}{\alpha+q-K}.
\]
Taking \(\delta=0\) in \eqref{3-L2-m1}, we obtain
\begin{align}\label{1-T3-p1}
\int\sigma_k(A)\eta^\theta\leq\frac C{R^k}\int_{U_R}|\nabla u|^K\eta^{\theta-k}.
\end{align}
Denote
\[
\begin{aligned}
I&=\int_{U_R}|\nabla u|^K\eta^{\theta-k},\\
X&=\int\sigma_k(A)\eta^\theta=\int u^\alpha|\nabla u|^q\eta^\theta,\\
Y&=\int u^{-\delta-1}|\nabla u|^{K+1}\eta^\theta.
\end{aligned}
\]
It follows immediately from Corollary \ref{3-Co-2} that
\begin{equation}\label{1-T3-p2}
X\leq \frac C{R^k}I
\end{equation}
and
\begin{equation}\label{1-T3-p3}
Y\leq \frac C R\int_{U_R}u^{-\delta}|\nabla u|^{K}\eta^{\theta-k}.
\end{equation}
We next employ several elementary inequalities to estimate \(Y\) and derive the following chain of estimates. Applying $\varepsilon$-Young inequality with conjugate exponents $\left(\frac{1+\delta}{\delta},1+\delta\right)$ to the right-hand side of the above equation yields:
\begin{align}\label{1-T3-p4}
\frac C R\int_{U_R}u^{-\delta}|\nabla u|^{K}\eta^{\theta-k}=&C\int_{U_R}\left(u^{-\delta-1}|\nabla u|^{K+1}\eta^\theta\right)^{\frac{\delta}{1+\delta}}
\left(R^{-1-\delta}|\nabla u|^{K-\delta}\eta^{\theta-k(1+\delta)}\right)^{\frac1{1+\delta}}\notag\\
\leq&\varepsilon\int_{U_R}
u^{-\delta-1}|\nabla u|^{K+1}\eta^\theta+C(\varepsilon)R^{-1-\delta}\int_{U_R}|\nabla u|^{K-\delta}\eta^{\theta-k(1+\delta)}\notag\\
\leq&\varepsilon Y+CR^{-1-\delta}\int_{U_R}|\nabla u|^{K-\delta}\eta^{\theta-k(1+\delta)}.
\end{align}
Substituting equation \eqref{1-T3-p4} back into equation \eqref{1-T3-p3}, taking $\varepsilon$ sufficiently small, and multiplying both sides of the inequality by $R^{1-k-\frac{\delta(\Lambda-pk)}K}$, we obtain
\begin{align}\label{1-T3-p5}
R^{1-k-\frac{\delta(\Lambda-pk)}K}Y\leq& CR^{1-k-\frac{\delta(\Lambda-pk)}K-1-\delta}\int_{U_R}|\nabla u|^{K-\delta}\eta^{\theta-k(1+\delta)}\notag\\
=&C\int_{U_R}R^{-k-\frac{\delta(\Lambda-k)}K}|\nabla u|^{K-\delta}\eta^{\theta-k(1+\delta)}.
\end{align}
Applying Young's inequality with conjugate exponents $\left(\frac K{K-\delta},\frac K\delta\right)$ to the right-hand side of the above equation, for $\theta>k(K+1)$, yields
\begin{align}\label{1-T3-p6}
R^{1-k-\frac{\delta(\Lambda-pk)}K}Y\leq&C\int_{U_R}\left(R^{-k}|\nabla u|^K\eta^{\theta-k}\right)^{\frac{K-\delta}K}
\left(R^{-\Lambda}\eta^{\theta-k(K+1)}\right)^{\frac{\delta}K}\notag\\
\leq&\frac C{R^k}\int_{U_R}|\nabla u|^K\eta^{\theta-k}+CR^{-\Lambda}\int_{U_R}\eta^{\theta-k(K+1)}\notag\\
\leq&\frac C{R^k}I+CR^{n-\Lambda}.
\end{align}
Combining \eqref{1-T3-p2} and \eqref{1-T3-p6}, we arrive at
\begin{equation}\label{1-T3-p7}
X+R^{1-k-\frac{\delta(\Lambda-pk)}K}Y\leq\frac C{R^k}I+CR^{n-\Lambda}.
\end{equation}
Applying the generalized $\varepsilon$-Young inequality with exponents $\left(\frac D{K(1+\delta)},\frac D{K\alpha},\frac D{\alpha+(1+\delta)(q-K)}\right)$ to $\frac 1{R^k}I$, for $\theta>\frac{kD}{\alpha+(1+\delta)(q-K)}$, yields
\begin{align}\label{1-T3-p8}
\frac 1{R^k}I\leq&\varepsilon\int_{U_R}\sigma_k(A)\eta^\theta+\varepsilon R^{1-k-\frac{\delta(\Lambda-pk)}K}
\int_{U_R}u^{-\delta-1}|\nabla u|^{K+1}\eta^\theta\notag\\
&+C(\varepsilon)R^{-\Lambda}\int_{U_R}\eta^{\theta-\frac{kD}{\alpha+(1+\delta)(q-K)}}\notag\\
\leq&\varepsilon(X+R^{1-k-\frac{\delta(\Lambda-pk)}K}Y)+C(\varepsilon)R^{n-\Lambda}.
\end{align}
Combining \eqref{1-T3-p7} and \eqref{1-T3-p8}, for a positive constant $C$, we can obtain
\begin{equation}\label{1-T3-p9}
X+R^{1-k-\frac{\delta(\Lambda-pk)}K}Y\leq CR^{n-\Lambda}.
\end{equation}
In this subcase, we separately handle the following two ranges of \(\Lambda\):

$(i)$ In the range $(n-pk)\alpha+(n-k)q<nK$,
Directly from equation \eqref{1-T3-p9}, we obtain
\begin{equation}\notag
\int_{B_R}u^{\alpha}|\nabla u|^q\leq X\leq CR^{n-\Lambda},
\end{equation}
which yields a contradiction as $R\to+\infty$.

$(ii)$ At the critical value $(n-pk)\alpha+(n-k)q=nK$, by the inequality \eqref{1-T3-p9}, yields
\begin{align}\label{1-T3-p10}
\int_{B_R}u^\alpha|\nabla u|^q&\leq\int u^\alpha|\nabla u|^q\eta^\theta=X\notag\\
&\leq X+R^{1-k-\frac{\delta(\Lambda-pk)}K}Y\notag\\
&\leq C.
\end{align}
Since the above estimate holds for any \(R \geq 1\), by the monotone convergence theorem,
\begin{equation}\notag
\int u^{\alpha}|\nabla u|^q=\lim_{R\to+\infty}\int_{B_R}u^{\alpha}|\nabla u|^q\leq C.
\end{equation}
Hence,
\begin{equation}\label{1-T3-p11}
\int_{U_R}u^{\alpha}|\nabla u|^q\longrightarrow 0,
\ \ R\to+\infty.
\end{equation}
By the Bishop-Gromov volume comparison theorem and H\"{o}lder inequality with exponents $\left(\frac{D}{K(1+\delta)},\frac{D}{K\alpha},\frac{D}{\alpha+(1+\delta)(q-K)}\right)$, for $\theta>\frac{kD}{\alpha+(1+\delta)(q-K)}$, we have
\begin{align}\label{1-T3-p12}
\frac 1{R^k}I\leq&
\left(\int_{U_R}u^{\alpha}|\nabla u|^q\eta^\theta\right)^{\frac{K(1+\delta)}D}\left(R^{1-k-\frac{\delta(n-pk)}K}\int_{U_R}u^{-\delta-1}|\nabla u|^{K+1}\eta^\theta\right)^{\frac{K\alpha}D}\notag\\
&\left(R^{-n}\int_{U_R}\eta^{\theta-\frac{kD}{\alpha+(1+\delta)(q-K)}}\right)^{\frac{\alpha+(1+\delta)(q-K)}D}\notag\\
\leq&C\left(\int_{U_R}u^{\alpha}|\nabla u|^q\right)^{\frac{K(1+\delta)}D}\left(R^{1-k-\frac{\delta(n-pk)}K}\int u^{-\delta-1}|\nabla u|^{K+1}\eta^\theta\right)^{\frac{K\alpha}D}\notag\\
\leq&C\left(\int_{U_R}u^{\alpha}|\nabla u|^q\right)^{\frac{K(1+\delta)}D},
\end{align}
where the last inequality follows from equation \eqref{1-T3-p9} by $\frac{K\alpha}D>0$.
Substituting equation \eqref{1-T3-p12} back into equation \eqref{1-T3-p2}, we obtain
$$
\int_{B_R}u^{\alpha}|\nabla u|^q\leq X\leq C\left(\int_{U_R}u^{\alpha}|\nabla u|^q\right)^{\frac{K(1+\delta)}D},
$$
which yields a contradiction as $R\to+\infty$.

\subsection{The case $k\geq\frac{n}{p}$}
\label{sec-pk-geq}
Suppose, by contradiction, that \eqref{1-th-main-1} admits a positive $\Gamma_k$-admissible solution $u\in C^3(\mathbb R^n)$.
We first claim that
\begin{equation}\label{1-T4-p0}
-\Delta_{pk}u=-\partial_i(|\nabla u|^{pk-2}u_i)
\geq0
\quad\text{in }\mathbb R^n.
\end{equation}
Indeed, since $pk\geq n$ and $1<p<n$, we have $k\geq2$.
At any point where $|\nabla u|=0$, since $k\geq2$ and $p>1$, we have $pk>2$. Hence, $-\Delta_{pk}u=0$ at every point where $|\nabla u|=0$.
On the other hand, at any point where $|\nabla u|>0$, it follows from \eqref{2-P2-m1} that
\begin{align*}
T_{ij}^1u_i u_j=&\sigma_1(A)|\nabla u|^2-A_{ji}u_i u_j\\
=&\sigma_1(A)|\nabla u|^2+(p-1)|\nabla u|^{p-2}u_{ij}u_i u_j.
\end{align*}
Taking $s=1$ in \eqref{3-L1-m1}, we obtain
\[
T_{ij}^1u_i u_j
\leq\frac{k(n-1)}{n(k-1)}
\sigma_1(A)|\nabla u|^2.
\]
Combining the above two relations, we have
\begin{align*}
-\Delta_{pk}u={}&-\partial_i\left(|\nabla u|^{p(k-1)}|\nabla u|^{p-2}u_i\right)\\
=&-|\nabla u|^{p(k-1)}\partial_i(|\nabla u|^{p-2}u_i)-p(k-1)|\nabla u|^{pk-4}u_{ij}u_i u_j\\
=&|\nabla u|^{p(k-1)}\sigma_1(A)-\frac{p(k-1)}{p-1}|\nabla u|^{p(k-1)-2}\left(T_{ij}^1u_i u_j-\sigma_1(A)|\nabla u|^2\right)\\
=&\frac{pk-1}{p-1}|\nabla u|^{p(k-1)}\sigma_1(A)-\frac{p(k-1)}{p-1}|\nabla u|^{p(k-1)-2}T_{ij}^1u_i u_j\\
\geq&\left(\frac{pk-1}{p-1}-\frac{p(k-1)}{p-1}\frac{k(n-1)}{n(k-1)}\right)|\nabla u|^{p(k-1)}\sigma_1(A)\\
=&\frac{pk-n}{n(p-1)}|\nabla u|^{p(k-1)}\sigma_1(A)\geq0,
\end{align*}
where the last inequality follows from $pk\geq n$ and $\sigma_1(A)>0$.
This proves \eqref{1-T4-p0}.

Let $\eta$ be a cut-off function satisfying
\eqref{3-1} and choose
\[
\theta>\max\{n+k,pk\}.
\]
Multiplying \eqref{1-T4-p0} by
$u^{1-pk}\eta^\theta$ and integrating by parts
over $\mathbb R^n$, we obtain
\begin{align*}
0\leq&-\int\partial_i(|\nabla u|^{pk-2}u_i)u^{1-pk}\eta^\theta\\
=&\int|\nabla u|^{pk-2}u_i\partial_i(u^{1-pk}\eta^\theta)\\
=&-(pk-1)\int\left(\frac{|\nabla u|}{u}\right)^{pk}\eta^\theta+\theta\int|\nabla u|^{pk-2}u_i\eta_iu^{1-pk}\eta^{\theta-1}.
\end{align*}
It follows from \eqref{3-1} that
\begin{align}\label{1-T4-p1}
\int\left(\frac{|\nabla u|}{u}\right)^{pk}\eta^\theta\leq&\frac{\theta}{pk-1}\int|\nabla u|^{pk-2}u_i\eta_iu^{1-pk}\eta^{\theta-1}\notag\\
\leq&C\int_{U_R}\left(\frac{|\nabla u|}{u}\right)^{pk-1}|\nabla\eta|\eta^{\theta-1}\notag\\
\leq&\frac{C}{R}\int_{U_R}\left(\frac{|\nabla u|}{u}\right)^{pk-1}\eta^{\theta-1}.
\end{align}
Applying $\varepsilon$-Young's inequality with conjugate exponents $\left(\frac{pk}{pk-1},pk\right)$ to the right-hand side of \eqref{1-T4-p1}, for $\theta>pk$, we obtain
\begin{align}\notag\\
\frac{C}{R}\int_{U_R}\left(\frac{|\nabla u|}{u}\right)^{pk-1}\eta^{\theta-1}\leq&\varepsilon\int_{U_R}\left(\frac{|\nabla u|}{u}\right)^{pk}\eta^\theta+C(\varepsilon)R^{-pk}\int_{U_R}\eta^{\theta-pk}\notag\\
\leq&\varepsilon\int\left(\frac{|\nabla u|}{u}\right)^{pk}\eta^\theta+C(\varepsilon)R^{-pk}\int_{U_R}\eta^{\theta-pk}\notag\\
\leq&\varepsilon\int\left(\frac{|\nabla u|}{u}\right)^{pk}\eta^\theta+C(\varepsilon)R^{n-pk}.
\end{align}
Combining the above two inequalities and taking $\varepsilon>0$ sufficiently small, we obtain
\begin{equation}\label{1-T4-p2}
\int_{B_R}\left(\frac{|\nabla u|}{u}\right)^{pk}\leq\int\left(\frac{|\nabla u|}{u}\right)^{pk}\eta^\theta\leq CR^{n-pk}.
\end{equation}

We now distinguish the following two cases.

$(i)$ In the range $pk>n$.
Since $n-pk<0$, for any fixed $R_0>0$ and $R>R_0$, it follows from \eqref{1-T4-p2} that
\begin{equation}\label{1-T4-p4}
0\leq\int_{B_{R_0}}\left(\frac{|\nabla u|}{u}\right)^{pk}
\leq\int_{B_R}\left(\frac{|\nabla u|}{u}\right)^{pk}\leq CR^{n-pk}.
\end{equation}
Letting $R\to+\infty$ in \eqref{1-T4-p4}, we obtain
\[
\int_{B_{R_0}}\left(\frac{|\nabla u|}{u}\right)^{pk}=0.
\]
Since $R_0>0$ is arbitrary and $u>0$, we conclude that
\[
|\nabla u|\equiv0
\quad\text{in }\mathbb R^n.
\]
Consequently, $u$ is constant and hence $\sigma_k(A)\equiv0$, which contradicts the positive $\Gamma_k$-admissibility of $u$.

$(ii)$ At the critical value $pk=n$.
In this case, by \eqref{1-T4-p2}, we have
\begin{equation}\label{1-T4-p5}
\int_{B_R}\left(\frac{|\nabla u|}{u}\right)^{pk}\leq C.
\end{equation}
Since the above estimate holds for every $R>0$, the monotone convergence theorem yields
\[
\int_{\mathbb R^n}\left(\frac{|\nabla u|}{u}\right)^{pk}
=\lim_{R\to+\infty}\int_{B_R}\left(\frac{|\nabla u|}{u}\right)^{pk}
\leq C.
\]
Consequently,
\begin{equation}\label{1-T4-p6}
\int_{U_R}\left(\frac{|\nabla u|}{u}\right)^{pk}\longrightarrow0,\ \ R\to+\infty.
\end{equation}
Applying H\"older's inequality with conjugate exponents $\left(\frac{pk}{pk-1},pk\right)$ to the right-hand side of \eqref{1-T4-p1}, we obtain
\begin{align}\label{1-T4-p7}
\int_{B_R}\left(\frac{|\nabla u|}{u}\right)^{pk}\leq{}&\int\left(\frac{|\nabla u|}{u}\right)^{pk}\eta^\theta\notag\\
\leq{}&\frac{C}{R}\int_{U_R}\left(\frac{|\nabla u|}{u}\right)^{pk-1}\eta^{\theta-1}\notag\\
\leq{}&\frac{C}{R}\left[\int_{U_R}\left(\frac{|\nabla u|}{u}\right)^{pk}\eta^\theta\right]^{\frac{pk-1}{pk}}\left(\int_{U_R}\eta^{\theta-pk}\right)^{\frac1{pk}}\notag\\
\leq{}&CR^{-1+\frac{n}{pk}}\left[\int_{U_R}\left(\frac{|\nabla u|}{u}\right)^{pk}\right]^{\frac{pk-1}{pk}}\notag\\
={}&C\left[\int_{U_R}\left(\frac{|\nabla u|}{u}\right)^{pk}\right]^{\frac{pk-1}{pk}}.
\end{align}
Combining \eqref{1-T4-p6} and \eqref{1-T4-p7} and letting $R\to+\infty$, we obtain
\[
\int_{\mathbb R^n}\left(\frac{|\nabla u|}{u}\right)^{pk}=0.
\]
It follows that $u$ is constant in $\mathbb R^n$, which again contradicts the positive $\Gamma_k$-admissibility of $u$.
This completes the proof of Theorem~\ref{1-Th-1}.

\section{Proofs of Corollaries \ref{1-Co-1}-\ref{1-Co-3}}
In this section, we prove Corollaries \ref{1-Co-1}--\ref{1-Co-3}.
For $pk\geq n$, Corollaries~\ref{1-Co-1} and~\ref{1-Co-2} follow directly from the argument in Section~\ref{sec-pk-geq}, which uses only the positivity and $\Gamma_k$-admissibility of $u$. Thus, it suffices to consider $pk<n$ in the proofs of these two corollaries.
\subsection{Proof of Corollary 1.2}
For $pk<n$, it follows from \eqref{1-th-main-2} that
\[
pk-q\geq pk-\frac{n(p-1)k}{n-k}
=\frac{k(n-pk)}{n-k}>0.
\]
Suppose that \eqref{1-C1-m1} admits a positive $\Gamma_k$-admissible solution $u$.
Let
\[
v(x)=u\left(C_0^{\frac1{pk-q}}x\right).
\]
By the homogeneity of the $p$-Hessian operator, we have
\begin{align*}
\sigma_k(A[v](x))
&=C_0^{\frac{pk}{pk-q}}
\sigma_k(A[u])\left(C_0^{\frac1{pk-q}}x\right)\\
&=C_0^{\frac{pk}{pk-q}-1-\frac q{pk-q}}
v^\alpha|\nabla v|^q\\
&=v^\alpha|\nabla v|^q.
\end{align*}
Since $v$ is also positive and $\Gamma_k$-admissible, this contradicts Theorem \ref{1-Th-1}.

For $pk<n$, the case $q=0$ follows from \cite{CHW2025}. Hence, it suffices to consider $pk<n$ and $q>0$ in the proof of the Corollary \ref{1-Co-2}.
\subsection{Proof of Corollary 1.3}
Suppose that \eqref{1-C2-m1} admits a positive $\Gamma_k$-admissible solution $u$. For $pk<n$, it follows from the Newton-Maclaurin inequality in Proposition \ref{2-P-3} that
\begin{align}\label{1-C2-p1}
u^\alpha|\nabla u|^q=\frac{\sigma_k(A)}{\sigma_l(A)}\leq\frac{(C_n^k)^{l/k}}{C_n^l}[\sigma_k(A)]^{\frac{k-l}{k}}.
\end{align}
Consequently,
\begin{equation}\label{1-C2-p2}
C\sigma_k(A)\geq
u^{\frac{k\alpha}{k-l}}
|\nabla u|^{\frac{kq}{k-l}},
\end{equation}
where $C$ is a positive constant depending only on $n$, $k$ and $l$.
By \eqref{1-C2-m2}, we have
\[
0\leq\frac{kq}{k-l}\leq\frac{n(p-1)k}{n-k}
\]
and
\begin{align*}
\frac{k\alpha}{k-l}&\leq\frac{k}{k-l}\frac{n(p-1)(k-l)-(n-k)q}{n-pk}\\
&=\frac{n(p-1)k-(n-k)\frac{kq}{k-l}}{n-pk}.
\end{align*}
Moreover, when $q>0$, the $\Gamma_k$-admissibility of $u$ and \eqref{1-C2-m1} imply that $|\nabla u|>0$ in $\mathbb R^n$. Hence, \eqref{1-C2-p2} contradicts Remark \ref{1-Re-1}.

The case $q=0$ follows directly from \cite{CHW2025}. Hence, we may assume that $q>0$ in the proof of Corollary \ref{1-Co-3}.
\subsection{Proof of Corollary 1.4}
Suppose that \eqref{1-C3-m1} admits such a positive solution $u$.
Since
\[
\sigma_1(\mathcal A)=(n-1)(-\Delta_pu)>0,
\]
it follows from the Newton-Maclaurin inequality that
\begin{align*}
u^\alpha|\nabla u|^q&=\frac{\sigma_k(\mathcal A)}{\sigma_l(\mathcal A)}\\
&\leq\frac{C_n^k}{C_n^l}\left(\frac{\sigma_1(\mathcal A)}{n}\right)^{k-l}\\
&=\frac{C_n^k}{C_n^l}\left(\frac{n-1}{n}\right)^{k-l}(-\Delta_pu)^{k-l}.
\end{align*}
Consequently,
\begin{equation}\label{1-C3-p1}
C(-\Delta_pu)\geq u^{\frac{\alpha}{k-l}}|\nabla u|^{\frac{q}{k-l}}.
\end{equation}
In view of \eqref{1-C3-m2}, we have
\[
0\leq\frac{q}{k-l}
\leq\frac{n(p-1)}{n-1}
\]
and
\[
\frac{\alpha}{k-l}\leq\frac{n(p-1)-(n-1)\frac{q}{k-l}}{n-p}.
\]
For $q>0$, equation \eqref{1-C3-m1} implies that $|\nabla u|>0$ in $\mathbb R^n$. Applying Remark \ref{1-Re-1} with $k=1$ to \eqref{1-C3-p1}, we obtain a contradiction.

\section{Proof of Theorem \ref{1-Th-2}}
Suppose, by contradiction, that $u\in C^3(\mathbb R^n)$ is a positive $\Gamma_k$-admissible solution of \eqref{2-Th-m3}. Since $\sigma_k(A)>0$ and $q>0$, it follows from \eqref{2-Th-m3} that
\[
|\nabla u|>0\quad\text{in }\mathbb R^n.
\]
Let $\eta\in C_c^\infty(B_{2R})$ be a cut-off function satisfying
\[
0\leq\eta\leq 1,\qquad
\eta=1\quad\text{in }B_R,\qquad
|\nabla\eta|\leq\frac{C}{R},
\]
and let $U_R=B_{2R}\setminus B_R$. Throughout the proof, all integrals without an explicit domain are taken over $\mathbb R^n$, and $C$ denotes a positive constant independent of $R$, which may vary from line to line.
It follows from \eqref{2-Th-m1} that
\begin{align*}
n[\alpha+q-(p-1)k]
=pk\alpha+kq>0.
\end{align*}
Choose
\[
0<\delta<\min\left\{(p-1)k,\frac{\alpha+q-(p-1)k}{1+|q-(p-1)k|}\right\}
\]
and
\[
\theta>\max\left\{n+k,\,k[(p-1)k+1],\,\frac{k\{[(p-1)k+1]\alpha+(1+\delta)q\}}{\alpha+(1+\delta)[q-(p-1)k]}\right\}.
\]
Denote
\begin{align*}
M(R)&=\int_{B_R}\sigma_k(A),\\
X&=\int\sigma_k(A)\eta^\theta,\\
I&=\int_{U_R}|\nabla u|^{(p-1)k}\eta^{\theta-k},\\
Y&=\int u^{-\delta-1}|\nabla u|^{(p-1)k+1}\eta^\theta.
\end{align*}
Applying \eqref{3-L2-m1} with $\delta=0$ and \eqref{3-L2-m2} with $\delta>0$ chosen above, we obtain
\begin{equation}\label{log-4.1}
M(R)\leq X\leq\frac{C}{R^k}I
\end{equation}
and
\begin{equation}\label{log-4.2}
Y\leq\frac{C}{R}\int_{U_R}u^{-\delta}|\nabla u|^{(p-1)k}\eta^{\theta-k}.
\end{equation}
In particular, by \eqref{log-4.1}, we have
\begin{equation}\label{log-4.3}
I\geq C^{-1}R^kM(R)\geq C^{-1}R^kM(1)
\end{equation}
for all $R\geq 1$. Consequently, $I\to+\infty$ as $R\to+\infty$.
It follows from \eqref{log-4.2} and $\varepsilon$-Young's inequality where $\varepsilon^{\frac{\delta+1}{\delta}}=\frac12$ that
\begin{align*}
Y\leq&\frac{C}{R}\int_{U_R}u^{-\delta}|\nabla u|^{(p-1)k}\eta^{\theta-k}\\
\leq&\frac{1}{2}\int_{U_R}u^{-\delta-1}|\nabla u|^{(p-1)k+1}\eta^\theta+\frac{C}{R^{1+\delta}}\int_{U_R}|\nabla u|^{(p-1)k-\delta}\eta^{\theta-k(1+\delta)}\\
\leq&\frac{1}{2}Y+\frac{C}{R^{1+\delta}}\int_{U_R}|\nabla u|^{(p-1)k-\delta}\eta^{\theta-k(1+\delta)},
\end{align*}
which is equivalent to
\[
Y\leq\frac{C}{R^{1+\delta}}\int_{U_R}|\nabla u|^{(p-1)k-\delta}\eta^{\theta-k(1+\delta)}.
\]
Since $0<\delta<(p-1)k$, applying H\"older's inequality again, we have
\begin{align}\label{log-4.4}
Y\leq&\frac{C}{R^{1+\delta}}\int_{U_R}|\nabla u|^{(p-1)k-\delta}\eta^{\theta-k(1+\delta)}\notag\\
\leq&\frac{C}{R^{1+\delta}}\left(\int_{U_R}|\nabla u|^{(p-1)k}\eta^{\theta-k}\right)^{\frac{(p-1)k-\delta}{(p-1)k}}\left(\int_{U_R}\eta^{\theta-k[(p-1)k+1]}\right)^{\frac{\delta}{(p-1)k}}\notag\\
\leq&\frac{C}{R^{1+\delta}}I^{\frac{(p-1)k-\delta}{(p-1)k}}|U_R|^{\frac{\delta}{(p-1)k}}\notag\\
\leq&CR^{-1-\delta+\frac{n\delta}{(p-1)k}}I^{\frac{(p-1)k-\delta}{(p-1)k}}.
\end{align}

Let
\[
E_R=\left\{x\in U_R:u(x)\geq R^{-\frac{n}{(p-1)k}},\quad|\nabla u(x)|\geq R^{-\frac{n}{(p-1)k}}\right\}.
\]
We claim that
\begin{equation}\label{log-4.5}
I\leq 2\int_{E_R}|\nabla u|^{(p-1)k}\eta^{\theta-k}
\end{equation}
for all sufficiently large $R$.
Indeed, applying Corollary \ref{3-Co-2} with $s=k$ and $\delta=(p-1)k$, we obtain
\begin{align*}
\int\left(\frac{|\nabla u|}{u}\right)^{pk}\eta^\theta\leq\frac{C}{R^k}\int_{U_R}\left(\frac{|\nabla u|}{u}\right)^{(p-1)k}\eta^{\theta-k}.
\end{align*}
Since $\theta>n+k>pk$, it follows from H\"older's inequality that
\begin{align*}
\int_{U_R}\left(\frac{|\nabla u|}{u}\right)^{(p-1)k}\eta^{\theta-k}\leq&\left[\int_{U_R}\left(\frac{|\nabla u|}{u}\right)^{pk}\eta^\theta\right]^{\frac{p-1}{p}}\left(\int_{U_R}\eta^{\theta-pk}\right)^{\frac{1}{p}}\\
\leq&CR^{\frac{n}{p}}\left[\int\left(\frac{|\nabla u|}{u}\right)^{pk}\eta^\theta\right]^{\frac{p-1}{p}}\\
\leq&CR^{\frac{n-(p-1)k}{p}}\left[\int_{U_R}\left(\frac{|\nabla u|}{u}\right)^{(p-1)k}\eta^{\theta-k}\right]^{\frac{p-1}{p}}.
\end{align*}
Consequently,
\begin{equation}\label{log-4.6}
\int_{U_R}\left(\frac{|\nabla u|}{u}\right)^{(p-1)k}\eta^{\theta-k}\leq CR^{n-(p-1)k}.
\end{equation}
On the other hand, by the definition of $E_R$, for any $x\in U_R\setminus E_R$, either
\[
|\nabla u(x)|<R^{-\frac{n}{(p-1)k}}\quad\text{or}\quad u(x)<R^{-\frac{n}{(p-1)k}}.
\]
In the former case, we have
\[
|\nabla u|^{(p-1)k}\leq R^{-n},
\]
while in the latter case,
\[
|\nabla u|^{(p-1)k}=u^{(p-1)k}\left(\frac{|\nabla u|}{u}\right)^{(p-1)k}\leq R^{-n}\left(\frac{|\nabla u|}{u}\right)^{(p-1)k}.
\]
Hence,
\[
|\nabla u|^{(p-1)k}\leq R^{-n}\left[1+\left(\frac{|\nabla u|}{u}\right)^{(p-1)k}\right]\quad\text{in }U_R\setminus E_R.
\]
Combining this with \eqref{log-4.6}, we obtain
\begin{align}\label{log-4.7}
\int_{U_R\setminus E_R}|\nabla u|^{(p-1)k}\eta^{\theta-k}\leq{}&R^{-n}\int_{U_R\setminus E_R}\left[1+\left(\frac{|\nabla u|}{u}\right)^{(p-1)k}\right]\eta^{\theta-k}\notag\\
\leq&R^{-n}\int_{U_R}\eta^{\theta-k}+R^{-n}\int_{U_R}\left(\frac{|\nabla u|}{u}\right)^{(p-1)k}\eta^{\theta-k}\notag\\
\leq&R^{-n}|U_R|+CR^{-n}R^{n-(p-1)k}\notag\\
\leq&C+CR^{-(p-1)k}\notag\\
\leq&C.
\end{align}
Since $I\to+\infty$ as $R\to+\infty$ by \eqref{log-4.3}, it follows from \eqref{log-4.7} that, for all sufficiently large $R$,
\begin{align*}
I=&\int_{U_R}|\nabla u|^{(p-1)k}\eta^{\theta-k}\\
=&\int_{E_R}|\nabla u|^{(p-1)k}\eta^{\theta-k}+\int_{U_R\setminus E_R}|\nabla u|^{(p-1)k}\eta^{\theta-k}\\
\leq&\int_{E_R}|\nabla u|^{(p-1)k}\eta^{\theta-k}+C\\
\leq&\int_{E_R}|\nabla u|^{(p-1)k}\eta^{\theta-k}+\frac{1}{2}I,
\end{align*}
which proves \eqref{log-4.5}.
Moreover, by the definition of $E_R$, we have
\begin{align*}
\log(e+u^{-1})&\leq\log(e+R^{\frac{n}{(p-1)k}})\leq C\log R,\\
\log(e+|\nabla u|^{-1})&\leq\log(e+R^{\frac{n}{(p-1)k}})\leq C\log R
\end{align*}
in $E_R$ for all sufficiently large $R$. It follows from \eqref{2-Th-m3} that
\begin{align}\label{log-4.8}
u^\alpha|\nabla u|^q={}&\sigma_k(A)[\log(e+u^{-1})]^\beta[\log(e+|\nabla u|^{-1})]^\gamma\notag\\
\leq&C(\log R)^{\beta+\gamma}\sigma_k(A)\quad\text{in }E_R.
\end{align}
Thus, by \eqref{log-4.5} and H\"older's inequality, we obtain
\begin{align}\label{log-4.9}
&I^{[(p-1)k+1]\alpha+(1+\delta)q}\notag\\
\leq&C\left(\int_{E_R}|\nabla u|^{(p-1)k}\eta^{\theta-k}\right)^{[(p-1)k+1]\alpha+(1+\delta)q}\notag\\
\leq&C\left(\int_{E_R}u^\alpha|\nabla u|^q\eta^\theta\right)^{(p-1)k(1+\delta)}\left(\int_{E_R}u^{-\delta-1}|\nabla u|^{(p-1)k+1}\eta^\theta\right)^{(p-1)k\alpha}|E_R|^{\alpha+(1+\delta)[q-(p-1)k]}\notag\\
\leq&C\left(\int_{E_R}u^\alpha|\nabla u|^q\eta^\theta\right)^{(p-1)k(1+\delta)}Y^{(p-1)k\alpha}R^{n\{\alpha+(1+\delta)[q-(p-1)k]\}}.
\end{align}
When $\alpha=0$, the factor involving $Y$ is omitted in the above application of H\"older's inequality.
Substituting \eqref{log-4.4} into \eqref{log-4.9}, we obtain
\begin{align*}
&I^{[(p-1)k+1]\alpha+(1+\delta)q}\\
\leq&C\left(\int_{E_R}u^\alpha|\nabla u|^q\eta^\theta\right)^{(p-1)k(1+\delta)}\left(R^{n\delta-(p-1)k(1+\delta)}I^{(p-1)k-\delta}\right)^\alpha R^{n\{\alpha+(1+\delta)[q-(p-1)k]\}}\\
=&C\left(\int_{E_R}u^\alpha|\nabla u|^q\eta^\theta\right)^{(p-1)k(1+\delta)}I^{[(p-1)k-\delta]\alpha}R^{k(1+\delta)(\alpha+q)}.
\end{align*}
Since $I>0$, by cancelling the common factor, it follows that
\begin{equation}\notag
I^{(1+\delta)(\alpha+q)}\leq{}CR^{k(1+\delta)(\alpha+q)}\left(\int_{E_R}u^\alpha|\nabla u|^q\eta^\theta\right)^{(p-1)k(1+\delta)}.
\end{equation}
Consequently,
\begin{equation}\label{log-4.10}
\left(\frac{I}{R^k}\right)^{\frac{\alpha+q}{(p-1)k}}\leq C\int_{E_R}u^\alpha|\nabla u|^q\eta^\theta.
\end{equation}
Combining \eqref{log-4.1}, \eqref{log-4.8} and \eqref{log-4.10}, we obtain
\begin{align}\label{log-4.11}
X^{\frac{\alpha+q}{(p-1)k}}\leq{}&C\left(\frac{I}{R^k}\right)^{\frac{\alpha+q}{(p-1)k}}\notag\\
\leq&C\int_{E_R}u^\alpha|\nabla u|^q\eta^\theta\notag\\
\leq&C(\log R)^{\beta+\gamma}\int_{E_R}\sigma_k(A)\eta^\theta\notag\\
\leq&C(\log R)^{\beta+\gamma}\int_{U_R}\sigma_k(A)\eta^\theta\notag\\
=&C(\log R)^{\beta+\gamma}[X-M(R)].
\end{align}
Finally, we derive a contradiction by summing over dyadic annuli. Since
\[
0<M(R)\leq X\leq M(2R)
\]
and the function
$t^{-\frac{\alpha+q}{(p-1)k}}$ is decreasing on $(0,+\infty)$, it follows from \eqref{log-4.11} that
\begin{align}\label{log-4.12}
\frac{1}{(\log R)^{\beta+\gamma}}\leq{}&C\frac{X-M(R)}{X^{\frac{\alpha+q}{(p-1)k}}}\notag\\
=&C\int_{M(R)}^XX^{-\frac{\alpha+q}{(p-1)k}}\,dt\notag\\
\leq&C\int_{M(R)}^Xt^{-\frac{\alpha+q}{(p-1)k}}\,dt\notag\\
\leq&C\int_{M(R)}^{M(2R)}t^{-\frac{\alpha+q}{(p-1)k}}\,dt.
\end{align}
Fix $R_0>1$ sufficiently large. Taking $R=2^jR_0$ in \eqref{log-4.12} and summing over $j=0,1,\ldots,N$, we obtain
\begin{align}\label{log-4.13}
\sum_{j=0}^N\frac{1}{[\log(2^jR_0)]^{\beta+\gamma}}\leq&C\sum_{j=0}^N\int_{M(2^jR_0)}^{M(2^{j+1}R_0)}t^{-\frac{\alpha+q}{(p-1)k}}\,dt\notag\\
=&C\int_{M(R_0)}^{M(2^{N+1}R_0)}t^{-\frac{\alpha+q}{(p-1)k}}\,dt\notag\\
\leq&C\int_{M(R_0)}^{+\infty}t^{-\frac{\alpha+q}{(p-1)k}}\,dt\notag\\
=&\frac{C(p-1)k}{\alpha+q-(p-1)k}[M(R_0)]^{1-\frac{\alpha+q}{(p-1)k}}\notag\\<&+\infty,
\end{align}
where we have used the fact that $\alpha+q>(p-1)k$.
Letting $N\to+\infty$ in \eqref{log-4.13}, we obtain
\[
\sum_{j=0}^{\infty}\frac{1}{(\log R_0+j\log 2)^{\beta+\gamma}}<+\infty,
\]
which contradicts the divergence of the above series for $\beta+\gamma\leq1$. This completes the proof.

\begin{ack}
The authors gratefully acknowledges the assistance of GPT-6.3 (Open AI) in the preparation of this manuscript. In particular, it provided helpful suggestions on the organization of the paper, the presentation of mathematical arguments, and the refinement of the English language. Its assistance in reviewing the relevant literature, improving the clarity of the proofs, and enhancing the logical coherence of the manuscript is also appreciated.
The authors takes full responsibility for the mathematical content, the accuracy of the references, and the conclusions presented in this paper.
\end{ack}

\bibliographystyle{Plain}

\end{document}